\documentclass[11pt]{article}

\usepackage[T1]{fontenc}
\usepackage{amsmath,amsthm,mathtools}
\usepackage[theoremfont]{newpxtext}
\usepackage{newpxmath}
\usepackage{tikz}
\usetikzlibrary{arrows.meta}
\usepackage{microtype,xcolor}
\usepackage{fancyhdr}
\usepackage{hyperref}
\usepackage[a4paper, left=3cm, right=3cm, top=2.8cm, bottom=2.8cm, headheight=14pt, headsep=18pt]{geometry}

\usepackage{titlesec}
\titleformat{\section}
  {\normalfont\large\bfseries\scshape}
  {\thesection.}
  {0.65em}
  {}
\titleformat{\subsection}
  {\normalfont\normalsize\bfseries}
  {\thesubsection.}
  {0.65em}
  {}
\titlespacing*{\section}
  {0pt}{22pt plus 4pt minus 2pt}{10pt}
\titlespacing*{\subsection}
  {0pt}{16pt plus 3pt minus 2pt}{7pt}

\newtheoremstyle{paperresult}
  {10pt plus 2pt minus 2pt}
  {10pt plus 2pt minus 2pt}
  {\thfamily}
  {0pt}
  {\bfseries}
  {.}
  {0.6em}
  {}
\newtheoremstyle{paperdefinition}
  {9pt plus 2pt minus 2pt}
  {9pt plus 2pt minus 2pt}
  {\normalfont}
  {0pt}
  {\bfseries}
  {.}
  {0.6em}
  {}

\theoremstyle{paperresult}
\newtheorem{theo}{Theorem}[section]
\newtheorem{prop}[theo]{Proposition}
\newtheorem{lem}[theo]{Lemma}
\newtheorem{coro}[theo]{Corollary}

\theoremstyle{paperdefinition}
\newtheorem{df}[theo]{Definition}
\newtheorem{ex}[theo]{Example}
\newtheorem{rmk}[theo]{Remark}

\DeclareMathOperator{\im}{Im}
\DeclareMathOperator{\id}{id}
\DeclareMathOperator{\Gal}{Gal}
\DeclareMathOperator{\res}{res}
\newcommand{\calC}{\mathcal C}
\newcommand{\calG}{\mathcal G}
\newcommand{\calS}{\mathcal S}
\newcommand{\calL}{\mathcal L}
\newcommand{\Z}{\mathbb Z}
\newcommand{\F}{\mathbb F}
\newcommand{\classp}{\mathrm{\boldsymbol{p}}}
\newcommand{\amC}{\mathbin{\amalg^{\calC}}}
\newcommand{\amS}{\mathbin{\amalg^{\calS}}}
\newcommand{\cic}[1]{\langle #1 \rangle}
\newcommand{\hZ}{\widehat{\mathbb Z}}

\newcommand{\bibdoi}[1]{\href{https://doi.org/#1}{\nolinkurl{doi:#1}}}
\newcommand{\exampleend}{\unskip\nobreak\hfill\ensuremath{\diamond}}

\providecommand{\keywords}[1]
{\small	\textbf{Keywords:} #1.}
\providecommand{\MSC}[1]
{\small	\textbf{MSC Classification:} #1.}

\definecolor{mygreen}{rgb}{0,0.3,0}
\definecolor{myred}{rgb}{0.4,0,0}
\definecolor{myblue}{rgb}{0.1,0.1,0.6}

\hypersetup{colorlinks=true,linkcolor=mygreen,citecolor=myred,urlcolor=myblue,bookmarksnumbered=true,
pdftitle={Embeddings of relatively projective profinite groups},
pdfauthor={Lucas C. Lopes},
pdfsubject={Profinite group theory},
pdfkeywords={relative projectivity, group-piles,free profinite products, absolute Galois groups}}

\title{\LARGE\bfseries
Embeddings of relatively projective profinite groups}

\author{
    \href{https://lcorrealopes.github.io/home/}
    {Lucas C. Lopes}\\[5pt]
    \small Departamento de Matemática\\
    \small Universidade Federal de Minas Gerais\\[2pt]
    \small \href{mailto:lucasclopes@ufmg.br}
    {lucasclopes@ufmg.br}
}

\date{\small\today}

\begin{document}

\maketitle

\begin{abstract}
We prove that if $(G,T)$ is a $\calC$-projective group-pile, then every homomorphism $\rho\colon G \to L$ of pro-$\calC$ groups injective on the stabilizers lifts to an embedding of $G$ in a free pro-$\calC$ product $K = L \amC F$, with $T$ embedded as a $G$-subspace of $L \backslash K$. We deduce a characterization of $\calC$-projective group-piles in terms of actions on $\calC$-simply connected profinite graphs and answer a question of K.~Ersoy and W.~Herfort on prosoluble subgroups of free profinite products. We also prove that if $(G,T)$ is a projective group-pile with pro-$p$ stabilizers, then the canonical epimorphism onto its maximal pro-$p$ quotient $G(p)$ splits and $G$ is an absolute Galois group if, and only if, $G(p)$ is.

\par\medskip
\noindent
\MSC{20E18, 20E08, 20E06, 12E30}

\par\smallskip
\noindent
\end{abstract}

\section{Introduction}

The profinite version of the Kurosh subgroup theorem does not hold, in general, for free profinite products (see \cite[\S10.7]{Rib17}). This led D.~Haran to introduce the notion of relatively projective profinite groups. In particular, he proved that a closed subgroup $G$ of a free profinite product is projective relative to the family of its intersections with the conjugates of the free factors (see \cite[Cor.~5.4]{Har87}). A natural question is whether the converse holds. More precisely, if a profinite group $G$ is projective relative to a family $\calG$ of closed subgroups, can $G$ be embedded in a free profinite product so that the non-trivial members of $\calG$ are precisely the non-trivial intersections of $G$ with conjugates of the free factors?

The notion of relative projectivity can also be considered in the context of group-piles. A group-pile $(G,T)$ consists of a profinite group $G$ acting on a profinite space $T$. We denote by $G_t$ the stabilizer of $t \in T$. In this context, P.~Zalesskii asked whether, given a projective group-pile $(G,T)$, one can embed $G$ in a free profinite product so that each $G_t$ is the intersection of $G$ with a conjugate of a free factor (see \cite[Problem~2]{Zal23}). For a finite family of subgroups, see also \cite[Prop.~1.4(5)]{Koe02}. For pro-$p$ groups, the corresponding embedding theorem was proved by D.~Haran and P.~Zalesskii (see \cite[Thm.~1.1 and Thm.~1.2]{HZ23}). For general profinite groups, P.~Zalesskii proved that such an embedding exists when the orbit map $T \to T/G$ admits a continuous section (see \cite[Prop.~2.5]{Zal23} and \cite[Prop.~4.10]{Zal24}). Such a section need not exist even in the pro-$p$ case (see \cite[Prop.~4.6]{HZ99}).

The main idea of this paper is to answer P.~Zalesskii's question (see \cite[Problem 2]{Zal23}) by extending the embedding theorems of D.~Haran and P.~Zalesskii (see \cite[Thm.~1.1 and Thm.~1.2]{HZ23}) to arbitrary non-trivial classes $\calC$ of finite groups closed under taking subgroups, quotients and extensions. We denote by $\amC$ the free pro-$\calC$ product and by $F(T)$ the free pro-$\calC$ group on a profinite space $T$. A pro-$\calC$ group-pile is $\calC$-projective if every finite rigid embedding problem for it in the pro-$\calC$ category has a solution (see Section~\ref{sec:embedding} below).

\begin{theo}\label{thm:embedding}
Let $(G, T)$ be a $\calC$-projective group-pile and $\rho\colon G \to L$ a homomorphism of pro-$\calC$ groups injective on each $G_t$. Set $X = T$ if $T \neq \varnothing$ and $X = G$ otherwise. Set $K = L \amC F(X)$ and $r\colon K \to L$ be the canonical retraction. Then there exists a monomorphism of group-piles
$$(\zeta,b)\colon (G,T) \to (K, L \backslash K)$$
such that $r\zeta = \rho$ and $\zeta(G)\cap K_y = 1$ for every $y$ in the complement of $b(T)$ in $(L \backslash K)$
\end{theo}

Let $\zeta\colon G \to K$ and $b\colon T \to L \backslash K$ be the embeddings in Theorem~\ref{thm:embedding}. If $b(t) = Lk$, then
$$\zeta(G_t) = \zeta(G) \cap k^{-1}Lk.$$
Thus, taking $\calC$ to be the class of all finite groups and $\rho$ to be the identity map onto a copy of $G$, we obtain an affirmative answer to \cite[Problem 2]{Zal23}. Moreover, if $G$ is finitely generated, then each $G_t$ is a retract of $G$, answering \cite[Problem 1(b)]{Zal23} positively (see Corollary~\ref{cor:retract}). We also obtain a partial answer to \cite[Problem 1(a)]{Zal23} (see Corollary~\ref{cor:finite orbits}).

To prove Theorem~\ref{thm:embedding} when $T \neq \varnothing$, we construct a subgroup $J$ of $K = L \amC F(T)$ and a closed $J$-invariant subspace $Y$ of $L \backslash K$ such that there is a rigid epimorphism $(J, Y) \to (G, T)$ (see Proposition~\ref{prop:rigid}). The advantage of this construction is that we need to choose representatives of the $G$-orbits only in finite $G$-space quotients of $T$. The required embeddings of $G$ and $T$ then follow from the $\calC$-projectivity of $(G,T)$.

We also obtained a characterization of $\calC$-projective group-piles (cf. \cite[Thm.~1.4]{HZ23} and \cite[Thm.~4.1]{Zal23}):

\begin{coro}\label{cor:simply connected}
A pro-$\calC$ group-pile $(G, T)$ is $\calC$-projective if, and only if, $G$ acts on a $\calC$-simply connected profinite graph $S$ with trivial edge stabilizers and $T$ embeds as a $G$-subspace of $V(S)$ containing every vertex with non-trivial stabilizer.
\end{coro}

Denote by $\calS$ the class of all finite soluble groups. Since $\calS$-simply connected profinite graphs are profinite trees, Corollary~\ref{cor:simply connected} gives a characterization of $\calS$-projective group-piles. Thus we obtain a stronger form of the forward implication in \cite[Problem 5]{Zal23}, without the assumption in \cite[Thm.~4.1(ii)]{Zal23} that $T \to T/G$ admits a continuous section. We also give an example showing that, if $\calC$ contains a non-soluble finite group, the hypothesis of $\calC$-simple connectivity in Corollary~\ref{cor:simply connected} cannot be replaced by the condition of being a profinite tree.

We also apply Theorem~\ref{thm:embedding} to prosoluble subgroups of free profinite products. Let $A$ and $B$ be pro-$p$ groups. K.~Ersoy and W.~Herfort asked whether every prosoluble subgroup of the free profinite product $A \amalg B$ is isomorphic to a subgroup of the free prosoluble product $A \amS B$ (see \cite[Question 3.2]{EH19}). P.~Zalesskii proved this for second countable prosoluble subgroups (in particular, finitely generated) of $A \amalg B$, where $A$ and $B$ can be arbitrary prosoluble groups (see \cite[Thm.~5.3]{Zal24}). We remove the second countability assumption.

\begin{theo}\label{thm:soluble}
Let $A$ and $B$ be prosoluble groups. Every prosoluble subgroup of $A \amalg B$ embeds in $A \amS B$.
\end{theo}

Let $H$ be a prosoluble subgroup of $A \amalg B$. The natural epimorphism $\pi\colon A \amalg B \to A \amS B$ need not be injective on $H$. However, its restriction to each intersection of $H$ with a conjugate of $A$ or $B$ is injective. This allows us to apply Theorem~\ref{thm:embedding} to $\pi|_H$.

Moreover, we can describe the images of these intersections under the embedding $\iota\colon H \to A \amS B$ constructed in the proof of Theorem~\ref{thm:soluble}. More precisely, for each $D \in \{A, B\}$ there exists a continuous map
$$\ell_D\colon A \amalg B \to A \amS B$$
such that
$$\iota(h) = (ghg^{-1})^{\ell_D(g)}$$
for every $g \in A \amalg B$ and $h \in H \cap D^g$, where we identify $D$ with its copy in $A \amS B$ (see Remark~\ref{rmk:conjugators}).

We also apply Theorem~\ref{thm:embedding} to the problem of realizing profinite groups as absolute Galois groups. Denote by $G(p)$ the maximal pro-$p$ quotient of a profinite group $G$ and by $G_k=\Gal(k_s/k)$ the absolute Galois group of a field $k$, where $k_s$ is a separable closure of $k$.

Let $H$ be the free profinite product of a sheaf of pro-$p$ groups. Then $H(p)$ is the free pro-$p$ product of the same sheaf (see \cite[Thm.~5.6.1]{Rib17}). Recently, T.~Bar-On constructed a section of the canonical epimorphism $H \to H(p)$ in the proof of \cite[Prop.~6]{Bar26} and proved that $H$ and $H(p)$ are realizable as absolute Galois groups in the same characteristics (see \cite[Thm.~7]{Bar26}). We extend both results to projective group-piles with pro-$p$ stabilizers and show that the canonical epimorphism can be realized as a restriction map.

\begin{theo}\label{thm:galois}
Let $p$ be a prime and $(G,T)$ a projective group-pile such that each $G_t$ is a pro-$p$ group. Then the canonical epimorphism $\pi\colon G \to G(p)$ splits. Moreover, for every $\ell$ equal to $0$ or a prime, $G$ is isomorphic to the absolute Galois group of a field of characteristic $\ell$ if, and only if, $G(p)$ is. More precisely, given a field $k$ and an isomorphism $\lambda\colon G(p) \to G_k$, there exist a regular extension $E/k$ and an isomorphism $\theta\colon G \to G_E$ such that
$$\res_{E/k}\theta = \lambda\pi.$$
In particular, $Ek_s$ is the maximal pro-$p$ extension of $E$.
\end{theo}

Theorem~\ref{thm:embedding} is used twice in the proof of Theorem~\ref{thm:galois}. First, applying it to the identity map of $G$ and using the Kurosh subgroup theorem for open subgroups, we show that every homomorphism from a stabilizer to a finite group extends to $G$ (see the proof of Proposition~\ref{prop:maximal-p}). Since each $G_t$ is pro-$p$, it follows that $\pi$ is injective on each $G_t$. The second application gives a relative form of Mel'nikov's criterion (see \cite[Prop.~2.4]{Mel99}). Namely, we show that if $(G,T)$ is a projective group-pile and $k$ is a field, then every homomorphism $\rho\colon G \to G_k$ injective on each $G_t$ can be realized as a restriction map (see Proposition~\ref{prop:galois-restriction}). For this, we combine Theorem~\ref{thm:embedding} with D.~Haran's construction in the proof of \cite[Thm.~9]{Har25}. Taking $\rho = \lambda\pi$ gives the desired realization.

By Corollary~\ref{cor:simply connected}, Theorem~\ref{thm:galois} also applies to every profinite group acting on a $\calC$-simply connected profinite graph with trivial edge stabilizers and pro-$p$ vertex stabilizers, where $\calC$ is the class of all finite groups.

\subsection*{Structure of the paper}

The paper is organized as follows. In Section~\ref{sec:embedding} we construct the rigid epimorphism of Proposition~\ref{prop:rigid} and prove Theorem~\ref{thm:embedding}. We then give a characterization of $\calC$-projective group-piles in terms of actions on $\calC$-simply connected profinite graphs, proving Corollary~\ref{cor:simply connected}. In Section~\ref{sec:theorem1.3} we apply Theorem~\ref{thm:embedding} to prosoluble subgroups of free profinite products and prove Theorem~\ref{thm:soluble}. Finally, in Section~\ref{sec:galois} we study the maximal pro-$p$ quotient of $G$ when $(G,T)$ is a projective group-pile with pro-$p$ stabilizers and prove Theorem~\ref{thm:galois}.

Throughout the paper, unless otherwise stated, $\calC$ denotes a class of groups closed under taking subgroups, quotients and extensions; actions are continuous; subgroups of profinite groups are closed; homomorphisms are continuous and generation means topological generation.

\section*{Acknowledgments}

The author is indebted to Thomas Weigel for many helpful discussions about relative projectivity. In particular, some ideas for the proof of Lemma~\ref{lem:finite} arose from discussions with Thomas in the afternoons at Bicocca during coffee breaks. The author is grateful to Pavel Zalesskii for pointing out the statement of Proposition~\ref{prop:simply connected}, which was the main motivation for this paper and also for many discussions about relative projectivity. The author was supported by CNPq, Grant 152746/2025-0.

\section{The embedding theorem and its consequences}\label{sec:embedding}

\subsection{Proof of Theorem~\ref{thm:embedding}}

We recall the terminology of \cite[\S\S4--5]{HZ23} and \cite[Defs. 4.1-4.4]{Zal24}.

\begin{df}
A {\it group-pile} $(G, T)$ consists of a profinite group $G$, a profinite space $T$ and an action of $G$ on $T$. Write $G_t$ for the stabilizer of $t \in T$. If $G$ is pro-$\calC$, we call $(G, T)$ a pro-$\calC$ group-pile. A {\it morphism} $(J, Y) \to (G, T)$ is a pair $(\eta, q)$, where $\eta \colon J \to G$ is a homomorphism and $q \colon Y \to T$ is a continuous map such that the diagram of action maps
$$\begin{tikzpicture}[>=Stealth, every node/.style={inner sep=2pt}]
\node (YJ) at (0,0)       {$Y \times J$};
\node (Y)  at (3.5,0)     {$Y$};
\node (TG) at (0,-1.6)    {$T \times G$};
\node (T)  at (3.5,-1.6)  {$T$};

\draw[->] (YJ) -- (Y);
\draw[->] (YJ) -- node[left]  {$q \times \eta$} (TG);
\draw[->] (Y)  -- node[right] {$q$} (T);
\draw[->] (TG) -- (T);
\end{tikzpicture}$$
commutes. It is a {\it monomorphism} if both maps are injective. It is a {\it rigid epimorphism} if both maps are onto, $\eta$ maps $J_y$ isomorphically onto $G_{q(y)}$ for each $y \in Y$ and $q$ induces a homeomorphism $Y/J \to T/G$.
\end{df}

\begin{df}
A pro-$\calC$ group-pile $(G, T)$ is {\it $\calC$-projective} if every diagram of pro-$\calC$ group-piles
$$\begin{tikzpicture}[>=Stealth, every node/.style={inner sep=2pt}]
\node (GT) at (3.4,0)     {$(G,T)$};
\node (BY) at (0,-1.8)    {$(B,Y)$};
\node (AX) at (3.4,-1.8)  {$(A,X)$};

\draw[dashed,->] (GT) -- node[above left] {$\psi$} (BY);
\draw[->] (GT) -- node[right] {$\varphi$} (AX);
\draw[-{Stealth[sep=-1.5pt] Stealth}]
  (BY) -- node[below] {$\alpha$} (AX);
\end{tikzpicture}$$
with $(B, Y)$ and $(A, X)$ finite and $\alpha$ a rigid epimorphism admits a lift $\psi$ making the diagram commute. When $\calC$ is the class of all finite groups we simply say {\it projective}.
\end{df}

\begin{rmk}
For other formulations of relative projectivity check \cite{Har87}, \cite{Pop03}, \cite{Koe02}, \cite{HJP07}, \cite{HJ21}. Set $\calG = \{G_t : t \in T\}$. By \cite[Prop.~5.7]{HZ23}, $(G,T)$ is projective if, and only if, $G$ is strongly $\calG$-projective in the sense of \cite[Def. 5.1.1]{HJ21} and $G_t \cap G_s = 1$ for all distinct $t, s \in T$. The terminology of strong $\calG$-projectivity is due to F.~Pop (see \cite[Rem. 5.1.6]{HJ21} and \cite[\S1]{Pop03}). If the orbit map $T \to T/G$ admits a continuous section, one can also consider relative projectivity in terms of the family of stabilizers of a system of representatives of the $G$-orbits in $T$ (see \cite[\S6]{Wil25}). We use the group-pile formulation since we are interested not only in embedding $G$ in a free pro-$\calC$ product but also in embedding the $G$-space $T$ in the corresponding coset space (see Theorem~\ref{thm:embedding}). Moreover, this formulation does not require the orbit map $T \to T/G$ to admit a continuous section.
\end{rmk}

Let $(G, T)$ be a pro-$\calC$ group-pile with $T \neq \varnothing$ and $\rho\colon G \to L$ a homomorphism of pro-$\calC$ groups. Consider $K = L \amC F(T)$, where $F(T)$ is the free pro-$\calC$ group on $T$ identifying $T$ with its image in $F(T)$. Following D.~Haran and P.~Zalesskii (see \cite[(6.4)]{HZ23}), write $t^{\bullet g}$ for the action of $g \in G$ on $t \in T$ to distinguish it from conjugation. Write $tG = \{t^{\bullet g} : g \in G\}$ for its orbit.

Let $r\colon K \to L$ be the canonical retraction and set $a_t = L t^{-1}$ for each $t \in T$. Given $t \in T$ and $g \in G$, there exists a unique $x \in K$ such that
$$a_t x = a_{t^{\bullet g}}, \qquad r(x) = \rho(g).$$
In fact, $a_t x = a_{t^{\bullet g}}$ if, and only if, $x = t\ell(t^{\bullet g})^{-1}$ for some $\ell \in L$. Since $T \subseteq \ker r$, we have $r(x) = \ell$. Thus, denoting this element by $d(t, g)$, we have
$$d(t, g) = t\rho(g)(t^{\bullet g})^{-1}.$$

Rather than imposing the relations $g = d(t, g)$ in $G \amC K$ (cf. \cite[(6.4)]{HZ23}), we consider the pair $(J, Y)$, where
$$J = \cic{d(t, g) : t \in T, g \in G}, \qquad Y = \bigcup_{t \in T} a_t J \subset L \backslash K.$$
Since $Y$ is the image of $T \times J$ under $(t, j) \mapsto a_t j$, it is a closed $J$-invariant subspace of $L \backslash K$. Thus $(J, Y)$ is a group-pile. Note that
$$a_t d(t, g) = a_{t^{\bullet g}}, \qquad d(t, g) d(t^{\bullet g}, h) = d(t, gh).$$
The second identity follows from the uniqueness observed above and expresses composition in the transformation groupoid $T \rtimes G$ (see \cite[Def. 4.11]{MZ15}). Since $T$ and $G$ are profinite and the action is continuous, $T \rtimes G$ is a profinite groupoid (see \cite[p. 502]{Mag74}), with object space $T$ and arrow space $T \times G$. In Remark~\ref{rmk:groupoid} we will see that $J$ is the universal pro-$\calC$ group of this groupoid whenever $\rho$ is injective on each $G_t$.

We shall show that, if $\rho$ is injective on each $G_t$, the assignments $d(t,g) \mapsto g$ and $a_t \mapsto t$ extend to a rigid epimorphism $(J,Y) \to (G,T)$. By projectivity, this epimorphism has a section, giving the required embeddings. To construct the epimorphism, we first need to understand the structure of $J$ and its action on $L \backslash K$ when $L$ and $T$ are finite. Note that we cannot assume at this stage that $\rho$ is injective on the stabilizers, since this property may be lost on passing to finite quotients.

When $T$ is finite, let $T_0$ be a set of representatives of the $G$-orbits in $T$. Each $t \in T$ can be written as $z^{\bullet s_t}$ for a unique $z \in T_0$ and some $s_t \in G$. Fix such an $s_t$ for each $t$, taking $s_z = 1$ for $z \in T_0$ and put $u_t = d(z, s_t)$.

\begin{lem}\label{lem:finite}
Suppose that $L$ and $T$ are finite. With the previous notation,
$$J = \left(\coprod^{\calC}_{z \in T_0} \rho(G_z)^{z^{-1}}\right) \amC F(\{u_t : t \in T \setminus T_0\}).$$
Moreover, $J$ acts freely on the complement of $Y$ in $L \backslash K$ and, for all $t, s \in T$,
\begin{equation}\label{eq:trans}
\{j \in J : a_t j = a_s\} = \{d(t, g) : t^{\bullet g} = s\}.
\end{equation}
\end{lem}

\begin{proof}
We first construct an open subgroup $U$ of $K$ for which \eqref{eq:trans} holds with $U$ in place of $J$. We shall then show that $J$ is a free factor of $U$.

Consider the finite $L$-space $T \times_G L$ obtained from $T \times L$ by identifying $(t^{\bullet g}, \ell)$ with $(t, \rho(g) \ell)$. Choose a prime $p$ with $C_p \in \calC$ and denote by $v_t$ the basis vector corresponding to $[t, 1]$ in the permutation module $V = \mathbb{F}_p[T \times_G L]$. Since $V \rtimes L$ belongs to $\calC$, the universal property of $K$ gives a homomorphism $K \to V \rtimes L$ fixing $L$ and sending each $t \in T$ to $v_t$. Identifying $L \backslash (V \rtimes L)$ with $V$ via $Lv \mapsto v$, the multiplication action on the coset space induces an action of $K$ on $V$ extending that of $L$ and satisfying $vt = v + v_t$.

Put $U = K_0$. Since $0t = v_t$, for $\ell \in L$ we have
$$t \ell s^{-1} \in U \Longleftrightarrow v_t \ell = v_s \Longleftrightarrow \ell = \rho(g), t^{\bullet g} = s \text{ for some } g \in G.$$
Since $a_t = Lt^{-1}$, the above equivalences give
$$\{u \in U : a_t u = a_s\} = U \cap tLs^{-1} = \{d(t, g) : t^{\bullet g} = s\}.$$
In particular, every generator of $J$ is in $U$, i.e., $J \leq U$. As the right-hand side is contained in $J$, we obtain \eqref{eq:trans}. In particular, $U_{a_t} = \rho(G_t)^{t^{-1}}$. Since $L$ fixes $0$, we have $L \leq U$. On the other hand, $0t = v_t \neq 0$, so $t \not\in U$. Thus $a_t = Lt^{-1}$ does not lie in the $U$-orbit of $L$.

The group $K = L \amC F(T)$ is the fundamental pro-$\calC$ group of a graph of groups with one vertex with vertex group $L$ and one loop with trivial edge group for each $t \in T$ (see \cite[Ex. 6.2.3(a)]{Rib17}). Its standard graph $S$ is $\calC$-simply connected and has vertex space $L \backslash K$ and edge space $K \times T$ (see \cite[\S6.3]{Rib17}). The edge $(k, t)$ joins $Lk$ to $Lt^{-1}k$ and the action of $K$ on $S$ is given by
$$(Lk)x = Lkx,\qquad (k,t)x = (kx,t).$$
Since $T$ is finite and $U$ is open in $K$, the quotient $S/U$ is finite.

Since $a_t U = a_s U$ if, and only if, $tG = sG$, and $a_t U \neq LU$ for every $t \in T$, the images of the edges $(1, z)$, $z \in T_0$, form a star in $S/U$. Choose a lift
of a maximal subtree containing the indicated star,
extending the lift of the star given by the edges
$(1,z)$, $z \in T_0$ (see \cite[\S6.6, pp. 214--215]{Rib17}). For $t \in zG \setminus \{z\}$, the edges $(1, t)$ and $(1, z)$ have distinct images in $S/U$ with the same endpoints, so the image of $(1, t)$ lies outside the subtree. Since $a_z u_t = a_t$, we may choose $(1, t)$ as its lift and $u_t$ as the corresponding stable letter, up to inversion.

By \cite[Thm.~6.6.1 and Ex. 6.2.3(a)]{Rib17} and the universal property of free pro-$\calC$ products,
$$U = \left(\left(\coprod^{\calC}_{z \in T_0} U_{a_z}\right) \amC F(\{u_t : t \in T \setminus T_0\})\right) \amC U',$$
where $U'$ is generated by the remaining vertex stabilizers and stable letters. Since $U_{a_z} = \{d(z, g) : g \in G_z\}$ and each $u_t$ belongs to $J$, the first factor is contained in $J$. Conversely, for $t \in zG$, we have $s_t g s_{t^{\bullet g}}^{-1} \in G_z$ and
\begin{equation}\label{eq:normal}
d(t, g) = u_t^{-1} d(z, s_t g s_{t^{\bullet g}}^{-1}) u_{t^{\bullet g}}.
\end{equation}
Thus $J$ is the first factor.

Since $U = J\amalg^\calC U'$ and the vertex stabilizers associated with the remaining vertex representatives are contained in $U'$, it follows from \cite[Cor.~7.1.5(a)]{Rib17} that $J$ acts freely on their $U$-orbits. On the other hand, since $U_{a_z} \leq J$ for each $z \in T_0$, if $a_zu$ has non-trivial $J$-stabilizer for some $u \in U$, then $J \cap J^u \neq 1$. By the same result, $u \in J$ and so $a_zu \in Y$. Thus $J$ acts freely on the complement of $Y$.
\end{proof}

We illustrate the construction in the proof of Lemma~\ref{lem:finite} and show how the free factors of $J$ can be used to define a homomorphism from $J$ to $G$.

\begin{ex}
Suppose that $C_2 \in \calC$, $G = \cic{a} \times \cic{b} \simeq C_2 \times C_2$ and $L = \cic{c} \simeq C_2$. Consider the homomorphism $\rho \colon G \to L$ given by $\rho(a) = c$, $\rho(b) = 1$, and
$$T = (\cic{a} \backslash G) \cup (\cic{ab} \backslash G).$$
Denote the points of the first orbit by $z_1,t_1$ and those of the second by $z_2,t_2$, with $t_i = z_i^{\bullet b}$. The stabilizers of the points in the first and second orbits are $\cic{a}$ and $\cic{ab}$, respectively. Thus $\rho$ is injective on the stabilizers but not on $G$.

Since $\rho(G_{z_i}) = L$, the space $T \times_G L$ consists of two points, one for each orbit of $G$ on $T$. Taking $p = 2$, we have $V = \mathbb{F}_2^2$, with basis vectors $v_1 = v_{z_1} = v_{t_1}$ and $v_2 = v_{z_2} = v_{t_2}$. The group $L$ acts trivially on $V$, while $z_i$ and $t_i$ act by translation by $v_i$. Then $U$ is the kernel of the homomorphism $K \to V$ killing $L$ and sending $z_i$ and $t_i$ to $v_i$, so $|K:U| = 4$.

Identifying the vertices of $S/U$ with the elements of $V$ and denoting by $e_s$ the image of the edge $(1,s)$, we have the following subgraph of $S/U$:
$$\begin{tikzpicture}
\node[circle,fill,inner sep=1.5pt,label=below:$v_1$] (v1) at (-3,0) {};
\node[circle,fill,inner sep=1.5pt,label=below:$0$] (v0) at (0,0) {};
\node[circle,fill,inner sep=1.5pt,label=below:$v_2$] (v2) at (3,0) {};
\draw[->] (v0) to[bend right=40] node[above] {$e_{z_1}$} (v1);
\draw[->,dashed] (v0) to[bend left=40] node[below] {$e_{t_1}$} (v1);
\draw[->] (v0) to[bend left=40] node[above] {$e_{z_2}$} (v2);
\draw[->,dashed] (v0) to[bend right=40] node[below] {$e_{t_2}$} (v2);
\end{tikzpicture}$$
The solid edges form the star which we extend to a maximal subtree, whereas the dashed edges correspond to the stable letters $u_{t_i} = z_i t_i^{-1}$. Thus
$$J = \cic{z_1 c z_1^{-1}} \amC \cic{z_2 c z_2^{-1}} \amC F(\{u_{t_1},u_{t_2}\}).$$
The universal property gives an epimorphism $\eta\colon J \to G$ sending $z_1 c z_1^{-1}$ to $a$, $z_2 c z_2^{-1}$ to $ab$ and both $u_{t_i}$ to $b$. By \eqref{eq:normal}, we have $\eta(d(t,g)) = g$ for all $t \in T$ and $g \in G$.

Note also that if we identify $z_1$ and $t_1$, the stabilizer of the resulting point $\bar z_1$ is $G$. Since $\rho(b) = 1$, we have $d(\bar z_1,b) = 1$ in the corresponding construction. Thus the assignment $d(\bar t,g) \mapsto g$ no longer defines a homomorphism.\exampleend
\end{ex}

As the example shows, injectivity on the stabilizers may be lost on passing to finite quotients. To construct the required epimorphism for arbitrary $L$ and $T$, we first construct homomorphisms into the finite quotients of $G$ and then pass to the inverse limit.

\begin{prop}\label{prop:rigid}
If $\rho$ is injective on each $G_t$, the assignments
$$d(t, g) \mapsto g, \qquad a_t \mapsto t$$
extend to a rigid epimorphism $(\eta, q) : (J, Y) \to (G, T)$. Moreover, $J$ acts freely on the complement of $Y$ in $L \backslash K$.
\end{prop}

\begin{proof}
Write $L = \varprojlim L_i$ and $T = \varprojlim T_i$, taking all pairs of finite quotients of $L$ and finite $G$-space quotients of $T$ (see \cite[Lem.~2.3(a),(b)]{HZ23}). Fix $G$, use the subscript $i$ for the objects constructed above with $\rho_i\colon G \to L_i$ and $T_i$, and denote the images of elements by the same subscript. By \cite[Ex.~5.1.3(b) and Prop.~5.1.7]{Rib17}, we have $K=\varprojlim_i K_i$. Since the image of $J$ in $K_i$ is $J_i$, it follows that $J = \varprojlim_i J_i$.

Fix an open normal subgroup $N$ of $G$. To construct a homomorphism $J \to G/N$ sending $d(t,g)$ to $gN$, it suffices to choose $i$ so that $\ker\rho_i \cap G_z \leq N$ for every $z\in T_i$. The closed sets
$$E_i = \{(t, g) \in T \times G : \rho_i(g) = 1, t_i^{\bullet g} = t_i\}$$
form a family filtered from below and, since $\ker \rho \cap G_t = 1$ for every $t \in T$, their intersection is $T \times \{1\}$. By compactness, $E_i \subset T \times N$ for some $i$, that is, $\ker \rho_i \cap G_z \leq N$ for every $z \in T_i$. Thus $\rho_i(h) \mapsto hN$ defines a homomorphism $\rho_i(G_z) \to G/N$. With the notation of Lemma~\ref{lem:finite} for $T_i$, the assignments $d_i(z, h) \mapsto hN$ for $h \in G_z$, $z \in T_0$, and $u_v \mapsto s_v N$ for $v \in T_i \setminus T_0$ define a homomorphism $J_i \to G/N$. By \eqref{eq:normal}, the following diagram commutes:
$$\begin{tikzpicture}[>=Stealth, every node/.style={inner sep=2pt}]
\node (TG) at (0,0)       {$T \times G$};
\node (J)  at (2.8,0)     {$J$};
\node (Ji) at (5.6,0)     {$J_i$};
\node (G)  at (0,-1.65)   {$G$};
\node (GN) at (5.6,-1.65) {$G/N$};

\draw[->] (TG) -- node[above] {$d$} (J);
\draw[->] (TG) -- node[left]  {$\pi_G$} (G);
\draw[-{Stealth[sep=-1.5pt] Stealth}] (J) -- (Ji);
\draw[->] (Ji) -- (GN);
\draw[-{Stealth[sep=-1.5pt] Stealth}] (G) -- (GN);
\end{tikzpicture}$$
The resulting homomorphisms $J \to G/N$ are compatible, since they are determined by the images of the $d(t, g)$ and so give an epimorphism $\eta \colon J \to G$ satisfying $\eta(d(t, g)) = g$.

We next show that \eqref{eq:trans} holds for arbitrary $L$ and $T$. If $a_t j = a_s$, the closed sets
$$\{g \in G : t_i^{\bullet g} = s_i, d_i(t_i, g) = j_i\}$$
are nonempty by Lemma~\ref{lem:finite} and form a family filtered from below. By compactness, there exists $g$ in their intersection, so $t^{\bullet g} = s$ and $d(t, g) = j$. The reverse inclusion follows from $a_t d(t, g) = a_{t^{\bullet g}}$.

Since $L = \varprojlim L_i$ and $Y_i$ is the image of $Y$ in $L_i \backslash K_i$, compactness gives
$$L \backslash K = \varprojlim (L_i \backslash K_i), \qquad Y = \varprojlim Y_i.$$
Suppose that $1 \neq j \in J$ fixes a point $w \in L \backslash K$. Since $J = \varprojlim J_i$, we have $j_i \neq 1$ for all sufficiently large $i$. As $j_i$ fixes $w_i$, Lemma~\ref{lem:finite} gives $w_i \in Y_i$ for all sufficiently large $i$ so that $w \in Y$.

If $a_t j = a_s k$, then by \eqref{eq:trans} there exists $g \in G$ such that $jk^{-1} = d(t, g)$ and $t^{\bullet g} = s$. Applying $\eta$, we obtain $t^{\bullet \eta(j)} = s^{\bullet \eta(k)}$, so $q(a_t j) = t^{\bullet \eta(j)}$ defines a map $q \colon Y \to T$ with $q(a_t) = t$ and $q(yj) = q(y)^{\bullet\eta(j)}$ for every $y \in Y$ and $j \in J$. It is continuous since $(t, j) \mapsto a_t j$ is a quotient map from $T \times J$ onto $Y$. By \eqref{eq:trans}, $a_t J = a_s J$ if, and only if, $tG = sG$, so $q$ induces a homeomorphism $Y/J \to T/G$. Taking $s = t$ in \eqref{eq:trans}, we have $J_{a_t} = \{d(t, g) : g \in G_t\}$, which maps isomorphically onto $G_t$ under $\eta$. Conjugating by $j \in J$, we obtain that $\eta$ maps $J_{a_tj}$ isomorphically onto $G_{q(a_tj)}$.
\end{proof}

\begin{proof}[Proof of Theorem~\ref{thm:embedding}]
Suppose first that $T \neq \varnothing$. By \cite[Prop.~5.4]{HZ23}, applied to pro-$\calC$ group-piles as in \cite[Proof of Prop.~4.10]{Zal24}, the rigid epimorphism $(\eta, q)$ of Proposition~\ref{prop:rigid} has a section $(\zeta, b)$. Thus $\zeta\colon G \to J$ and $b\colon T \to Y$ are embeddings satisfying $\eta\zeta = \id_G$, $qb = \id_T$ and $b(t^{\bullet g}) = b(t)\zeta(g)$.

For the canonical retraction $r \colon K \to L$ we have $r(d(t, g)) = \rho(g)$, so $r|_J = \rho \eta$. Then the following diagram commutes:
$$\begin{tikzpicture}[>=Stealth, every node/.style={inner sep=2pt}]
\node (G1) at (0,0)       {$G$};
\node (J)  at (2.6,0)     {$J$};
\node (K)  at (5.2,0)     {$K$};
\node (G2) at (2.6,-1.8)  {$G$};
\node (L)  at (5.2,-1.8)  {$L$};

\draw[{Hooks[width=5pt,length=3pt,left]}->]
  (G1) -- node[above] {$\zeta$} (J);
\draw[{Hooks[width=5pt,length=3pt,left]}->] (J) -- (K);
\draw[->] (G1) -- node[below left] {$\id_G$} (G2);
\draw[-{Stealth[sep=-1.5pt] Stealth}]
  (J) -- node[right] {$\eta$} (G2);
\draw[-{Stealth[sep=-1.5pt] Stealth}]
  (K) -- node[right] {$r$} (L);
\draw[->] (G2) -- node[below] {$\rho$} (L);
\end{tikzpicture}$$
In particular, $r\zeta = \rho$.

If $1 \neq \zeta(g)$ fixes $w \in L \backslash K$, then $w \in Y$ by Proposition~\ref{prop:rigid}. Since $(\eta, q)$ and $(\zeta, b)$ are morphisms of group-piles, $g = \eta(\zeta(g))$ fixes $q(w)$ and so $\zeta(g)$ fixes $b(q(w))$. Since $L$ is malnormal in $K$ by \cite[Cor.~7.1.5(a)]{Rib17}, a non-trivial element of $K$ fixes at most one point of $L \backslash K$. Thus $w = b(q(w)) \in b(T)$.

If $T = \varnothing$, then $G$ is projective as a pro-$\calC$ group. Put $K = L \amC F(G)$ and let $\sigma \colon K \to G$ be the epimorphism killing $L$ and sending the free generator
indexed by $g$ to $g$ for each $g \in G$. By projectivity, $(\rho, \id_G)\colon G \to L \times G$ lifts through the epimorphism $(r, \sigma) \colon K \to L \times G$ to a homomorphism $\zeta \colon G \to K$. Since $\sigma\zeta = \id_G$, $\zeta$ is an embedding and $\zeta(G) \cap \ker \sigma = 1$. As $\ker \sigma$ contains every conjugate of $L$, the action of $\zeta(G)$ on $L \backslash K$ is free.
\end{proof}

Let $\zeta\colon G \to K$ and $b\colon T \to L \backslash K$ be as in Theorem~\ref{thm:embedding} and $r\colon K \to L$ the canonical retraction. Since $k \mapsto Lk^{-1}$ is a homeomorphism from $\ker r$ to $L \backslash K$, we may write $b(t) = L k_t^{-1}$ with $k_t \in \ker r$ depending continuously on $t$. Since $b(t^{\bullet g}) = b(t)\zeta(g)$, we have $k_t^{-1}\zeta(g)k_{t^{\bullet g}} \in L$. Applying $r$ to this element gives
\begin{equation}\label{eq:conjugators}
\zeta(g) = k_t \rho(g) k_{t^{\bullet g}}^{-1}
\end{equation}
for $g \in G$ and $t \in T$.

The construction of $J$ involves the group $L$ and the homomorphism $\rho\colon G \to L$. The following observation shows that, under the hypotheses of Proposition~\ref{prop:rigid}, the group $J$ depends, up to canonical isomorphism, only on $(G,T)$.

\begin{rmk}\label{rmk:groupoid}
Under the hypotheses of Proposition~\ref{prop:rigid}, $J$ has a pro-$\calC$ presentation with generators indexed by $T \times G$ and defining relations
$$d(t, g) d(t^{\bullet g}, h) = d(t, gh).$$
In groupoid terminology, $J$ is the universal pro-$\calC$ group of the transformation groupoid $T \rtimes G$ (cf. the universal topological group of a topological groupoid in \cite[\S3.5]{BH76}).

In fact, let $c\colon T \times G \to D$ be a continuous map satisfying the same identity, where $D$ is a pro-$\calC$ group. To extend $d(t, g) \mapsto c(t, g)$ to a homomorphism it suffices, by uniqueness, to consider $D$ finite. As in the proof of Proposition~\ref{prop:rigid}, choose $i$ so that $c$ factors through $T_i \times G$ and $E_i \subset c^{-1}(1)$, which is possible since $c(t, 1) = 1$. Write $c_i$ for the induced map and use the notation of Lemma~\ref{lem:finite} for $T_i$. For $z \in T_0$, the map $c_i(z, -)$ is a homomorphism on $G_z$ which, by the condition on $E_i$, factors through $\rho_i(G_z)$. Thus the assignments $d_i(z, h) \mapsto c_i(z, h)$ for $h \in G_z$ and $u_v \mapsto c_i(z, s_v)$ for $v \in zG \setminus \{z\}$ define a homomorphism $J_i \to D$ by Lemma~\ref{lem:finite}. By \eqref{eq:normal} and the identity satisfied by $c_i$, its composite with $J \to J_i$ is the required homomorphism.
\end{rmk}

\begin{rmk}\label{rmk:converse}
Let $G \leq K = L \amC F$, with $F$ free pro-$\calC$. By \cite[Lem.~4.8]{Zal24} (cf. \cite[Lem.~5.12]{HZ23}), the group-pile $(G, L \backslash K)$ is $\calC$-projective and the stabilizers of distinct points intersect trivially. If $T$ is a closed $G$-invariant subspace of $L \backslash K$ on whose complement $G$ acts freely, then the two actions have the same non-trivial stabilizers, so $(G, T)$ is $\calC$-projective by \cite[Rem. 4.5]{Zal24}. Together with Theorem~\ref{thm:embedding} applied to $\rho = \id_G$, this characterizes $\calC$-projective group-piles.
\end{rmk}

\begin{coro}\label{cor:finite orbits}
Suppose that $\calC$ does not contain all finite groups.
Let $(G,T)$ be a projective group-pile with $G$ a finitely
generated pro-$\calC$ group. Set $T' = \{t \in T: G_t \neq 1\}$. Then $T'/G$ is finite.
\end{coro}

\begin{proof}
By Theorem~\ref{thm:embedding}, we may assume that $G \leq K = L \amalg F$ and that $T$ is a $G$-subspace of $L \backslash K$ where $L$ is a copy of $G$. By the preceding remark, the map $t \mapsto G_t$ is injective on $T'$. Since $G_{Lk} = G \cap L^k$, this map induces an injection of $T'/G$ into the set of $G$-conjugacy classes of non-trivial intersections $G \cap L^k$, $k \in K$. The latter set is finite by \cite[Cor.~4.4]{LZ26}.
\end{proof}

\subsection{Proof of Corollary~\ref{cor:simply connected}}

We recall some terminology concerning profinite graphs
(see \cite[Chaps. 2 and 3]{Rib17}).

\begin{df}
A {\it profinite graph} is a profinite space $\Gamma$ with a distinguished non-empty closed subset $V(\Gamma)$ and two continuous maps $d_i\colon \Gamma \to V(\Gamma)$, $i = 0,1$, whose restrictions to $V(\Gamma)$ are the identity.
\end{df}

We call $V(\Gamma)$ the vertex set, $E(\Gamma) = \Gamma \setminus V(\Gamma)$ the edge set and $d_0, d_1$ the incidence maps of $\Gamma$. A continuous map between profinite graphs commuting with the incidence maps is called a {\it qmorphism}. A qmorphism sending edges to edges is called a {\it morphism}.

Denote by $\pi(\calC)$ the set of primes involved in $\calC$. Let $\Gamma$ be a profinite graph and set $E^{\ast}(\Gamma) = \Gamma/V(\Gamma)$, with distinguished point $\ast$. For a profinite ring $R$, consider the chain complex $C(\Gamma, R)$
$$0 \longrightarrow [\![R(E^{\ast}(\Gamma),\ast)]\!] \xrightarrow{d} [\![RV(\Gamma)]\!] \xrightarrow{\varepsilon} R \longrightarrow 0,$$
where the terms in double brackets denote the free profinite $R$-modules on the corresponding (pointed, in the first case) spaces, $d(\bar{e}) = d_1(e) - d_0(e)$, $d(\ast) = 0$ and $\varepsilon(v) = 1$.

\begin{df}
A profinite graph $\Gamma$ is {\it connected} if $C(\Gamma, R)$ is exact at $[\![RV(\Gamma)]\!]$ for every profinite ring $R$ and is a {\it pro-$\calC$ tree} if $C(\Gamma, R)$ is exact for every pro-$\calC$ ring $R$.
\end{df}

It is worth noting that $\Gamma$ is a pro-$\calC$ tree if, and only if, $C(\Gamma,\F_p)$ is exact for every $p \in \pi(\calC)$ (cf. \cite[Lem.~2.4.1]{Rib17}). When $\pi(\calC)$ is the set of all primes, we simply say {\it profinite tree}.

\begin{df}
A {\it Galois $\calC$-covering} of a profinite graph $\Delta$ is a quotient map $\zeta\colon \Gamma \to \Delta = \Gamma/N$, where $N$ is a pro-$\calC$ group acting freely on $\Gamma$ by graph automorphisms. The covering is {\it connected} if $\Gamma$ is connected.
\end{df}

We call $N$ the associated group of the covering.

\begin{df}
A connected profinite graph $S$ is {\it $\calC$-simply connected} if the identity morphism $\id_S\colon S \to S$ is a universal Galois $\calC$-covering, i.e., for every connected Galois $\calC$-covering $\zeta\colon \Gamma \to \Delta$, every qmorphism $f\colon S \to \Delta$ and points $s \in S$, $x \in \Gamma$ with $f(s) = \zeta(x)$, there exists a unique qmorphism $\tilde{f}\colon S \to \Gamma$ such that $\zeta\tilde{f} = f$ and $\tilde{f}(s) = x$ (see \cite[\S3.3 and Thm.~3.7.1(b)]{Rib17}).
\end{df}

By \cite[Cor.~3.10.2]{Rib17}, every $\calC$-simply connected profinite graph is a pro-$\calC$ tree. The converse holds if $\calC$ consists of soluble groups (see \cite[Prop.~3.10.4(b)]{Rib17}), but does not hold in general.

The next proposition extends \cite[Thm.~4.1(i)]{Zal23} to $\calC$-simply connected profinite graphs (see also \cite[Thm.~1.4]{HZ23} for the pro-$p$ case). The idea of the proof is suggested by the transformation groupoid $V(S) \rtimes G$. The arrows relating the vertex stabilizers carry
information which is lost when considering the latter merely as subgroups of $G$. In fact, an arrow $v \xrightarrow{g} w$ gives $G_v^g = G_w$, whereas the converse need not hold. By rigidity, once we lift the images of the vertices, the arrows lift uniquely and so compatibly with composition. Since composition of arrows is given by multiplication in $G$,
if the lift of each $g \in G$ is independent of the vertex, these lifts define a homomorphism $G \to B$ and so should give a solution to the embedding problem.

\begin{prop}\label{prop:simply connected}
Let $G$ be a pro-$\calC$ group acting on a $\calC$-simply connected profinite graph $S$ with trivial edge stabilizers. Then $(G,V(S))$ is $\calC$-projective.
\end{prop}

\begin{proof}
Consider a finite rigid $\calC$-embedding problem
$$\begin{tikzpicture}[>=Stealth, every node/.style={inner sep=2pt}]
\node (GV) at (3.4,0)     {$(G,V(S))$};
\node (BY) at (0,-1.8)    {$(B,Y)$};
\node (AX) at (3.4,-1.8)  {$(A,X).$};

\draw[dashed,->] (GV) -- (BY);
\draw[->] (GV) -- node[right] {$(\varphi,f)$} (AX);
\draw[-{Stealth[sep=-1.5pt] Stealth}]
  (BY) -- node[below] {$(\alpha,q)$} (AX);
\end{tikzpicture}$$
Consider $N = \ker\alpha$ and the finite connected graph $\Gamma$ with vertex set $Y$ and edge set
$$E(\Gamma) = \{(y,z) \in Y \times Y : y \neq z\},$$
where $d_0(y,z) = y$ and $d_1(y,z) = z$. The action of $B$ on $Y$ induces an action on $\Gamma$ by $(y,z)b = (yb,zb)$. Since $(\alpha,q)$ is a rigid epimorphism, by \cite[Rem. 4.2]{HZ23} the induced morphism $(B/N,Y/N) \to (A,X)$ is an isomorphism of group-piles and $N \cap B_y = 1$ for every $y \in Y$. Thus $N$ acts freely on the vertices of $\Gamma$, so that the quotient map $p\colon \Gamma \to \Gamma/N$ is a connected Galois $\calC$-covering with associated group $N$ (see \cite[\S\S 3.1 and 3.3]{Rib17}). Identifying $Y/N$ with $X$, we have $p|_Y = q$.

Consider the clopen $G$-invariant subset
$$U = \{s \in S: f(d_0s) \neq f(d_1s)\}.$$
Since $U \subset E(S)$, the action of $G$ on $U$ is free so that the quotient map $U \to U/G$ admits a continuous section $\sigma\colon U/G \to U$ (see \cite[1.3.9]{Rib17}). Define a map $\tau\colon \im(\sigma) \to E(\Gamma/N)$ by choosing for each $s \in \im(\sigma)$ an edge $\tau(s)$ with $d_i\tau(s) = f(d_is)$, $i = 0,1$, depending only on $(f(d_0s), f(d_1s))$. It is not hard to see that $\tau$ is continuous, since by construction it is a composition of continuous maps. Since $U \simeq \im(\sigma) \times G$ as $G$-spaces (cf. \cite[Proof of Prop.~5.7.7]{Rib17}), the map $\tau$ extends to a continuous map on $U$ satisfying $\tau(sg) = \tau(s)\varphi(g)$. Since $U$ is clopen, we can further extend $\tau$ continuously to $S$ by setting $\tau(s) = f(d_0s) = f(d_1s)$ for $s \in S \setminus U$. By construction, $\tau\colon S \to \Gamma/N$ is a qmorphism extending $f$ and $(\varphi, \tau)$ is a morphism of group-piles (cf. \cite[Lemma 5.5]{HZ23}).

By \cite[Thm.~3.7.1(b)]{Rib17}, the identity morphism $\id_S\colon S \to S$ is a universal Galois $\calC$-covering. Fix $v \in V(S)$. By its universal property (see \cite[\S3.3, p. 74]{Rib17}), for each $y \in p^{-1}(\tau(v))$ there exists a unique qmorphism $u\colon S \to \Gamma$ with $u(v) = y$ making the following diagram
$$\begin{tikzpicture}[>=Stealth, every node/.style={inner sep=2pt}]
\node (S1) at (0,0)       {$S$};
\node (Ga) at (3.5,0)     {$\Gamma$};
\node (S2) at (0,-1.6)    {$S$};
\node (GN) at (3.5,-1.6)  {$\Gamma/N$};

\draw[dashed,->] (S1) -- node[above] {$u$} (Ga);
\draw[->] (S1) -- node[left]  {$\id_S$} (S2);
\draw[->] (Ga) -- node[right] {$p$} (GN);
\draw[->] (S2) -- node[below] {$\tau$} (GN);
\end{tikzpicture}$$
commute. Let $\calL$ be the set of qmorphisms $u\colon S \to \Gamma$ satisfying $pu = \tau$. The action of $N$ on $\Gamma$ induces an action on $\calL$ by $u^n(s) = u(s)n$. Given $u,w \in \calL$, there is a unique $n \in N$ such that $u(v)n = w(v)$. By uniqueness of lifts, $u^n=w$. It follows that $\calL$ is an $N$-torsor. The pullback $P = G\times_A B$ acts continuously on $\calL$ by
$$u^{(g,c)}(s) = u(sg^{-1})c.$$
Since $\calL$ is an $N$-torsor, the stabilizer $P_u$ of any $u \in \calL$ satisfies $P = P_uN$ and $P_u \cap N = 1$. Thus the canonical projection $P \to G$ restricts
to an isomorphism $P_u \to G$, giving the commutative diagram
$$\begin{tikzpicture}[>=stealth]
\node (Pu) at (0,0) {$P_u$};
\node (P)  at (2.25,0) {$P$};
\node (B)  at (4.5,0) {$B$};
\node (G)  at (2.25,-1.6) {$G$};
\node (A)  at (4.5,-1.6) {$A$};
\draw[{Hooks[width=3pt,length=3pt,left]}->] (Pu) -- (P);
\draw[->] (Pu) -- node[below left] {$\simeq$} (G);
\draw[->] (P) -- node[above] {$\pi_B$} (B);
\draw[->] (P) -- node[right] {$\pi_G$} (G);
\draw[->] (B) -- node[right] {$\alpha$} (A);
\draw[->] (G) -- node[below] {$\varphi$} (A);
\draw[dashed,->]
 (G.south west)
 .. controls (-1.6,-1.7) and (-1.15,0.64) ..
 (0.7,0.64)
 .. controls (1.8,0.64) and (3.7,0.64) ..
 (B.north west)
 node[pos=.48,above] {$\psi$};
\end{tikzpicture}$$
Let $\psi\colon G \to B$ be the composition of the inverse of this isomorphism with the projection $P \to B$. By the definition of $P$, we have
$\alpha\psi = \varphi$. Since $(g,\psi(g)) \in P_u$, we have $u(sg) = u(s)\psi(g)$ for every $s \in S$ and $g \in G$. Thus $(\psi,u|_{V(S)})$ is a morphism of group-piles. Since $pu = \tau$, $p|_Y = q$ and $\tau|_{V(S)} = f$, we have $qu|_{V(S)} = f$. Thus, $(\psi,u|_{V(S)})$ is the required solution.
\end{proof}

\begin{proof}[Proof of Corollary~\ref{cor:simply connected}]
Suppose that $(G,T)$ is $\calC$-projective. By Theorem~\ref{thm:embedding} with $\rho = \id_G$, there exist embeddings
$$\zeta\colon G \to K = G \amC F(X), \qquad b\colon T \to G \backslash K,$$
where $X = T$ if $T \neq \varnothing$ and $X = G$ otherwise. As in the proof of Lemma~\ref{lem:finite}, we can view $K$ as the fundamental pro-$\calC$ group of the graph of groups over a bouquet of loops indexed by $X$, with vertex group $G$ and trivial edge groups. Its standard graph $S$ is $\calC$-simply connected by \cite[Thm.~6.3.5]{Rib17}. By \cite[Lem.~6.3.2(a)]{Rib17}, the induced action of $G$ on $S$ via $\zeta$ has trivial edge stabilizers. Moreover, by Theorem~\ref{thm:embedding}, $G$ acts freely on $V(S) \setminus b(T)$, so $b(T)$ contains every vertex with non-trivial stabilizer.

Conversely, identifying $T$ with its image in $V(S)$, the group-pile $(G,V(S))$ is $\calC$-projective by Proposition~\ref{prop:simply connected}. Since $G$ acts freely on the complement of $T$ in $V(S)$, the two group-piles have the same non-trivial stabilizers. Thus $(G,T)$ is $\calC$-projective by \cite[Rem. 4.5]{Zal24}.
\end{proof}

\begin{ex}
Suppose that $\calC$ contains a non-soluble finite group $D$.

Let $P_1,... ,P_r$ be Sylow subgroups of $D$, one for each prime dividing $|D|$, and $\pi = \pi(\calC) = \{p: C_p \in \calC\}$. Consider the free prosoluble product
$$H = \coprod_{(i,d)\in I}^{s}P_{i,d},\qquad I = \{1,... ,r\}\times D,$$
where $P_{i,d}$ is a copy of $P_i$. Denoting by $p_{i,d}$ the copy of $p \in P_i$ in $P_{i,d}$, the group $D$ acts on $H$ by $p_{i,d}^{l}=p_{i,dl}$ for all $l \in D$. Set $L = H \rtimes D$ and $S$ the profinite graph with vertex and edge spaces
$$V(S) = D \backslash L \cup \bigcup_{i=1}^r P_{i,1}\backslash L,\qquad E(S) = \{1,...,r\} \times L,$$
where the endpoints of an edge $(i,l)$ are $Dl$ and $P_{i,1}l$. Since $L = DH$ and $P_{i,1}d = dP_{i,d}$ for every $d \in D$, the graph $S$, viewed as an $H$-graph, is the standard profinite tree of $H$. Thus $L$ acts on the profinite tree $S$ with trivial edge stabilizers.

Since $H$ is prosoluble and $L/H \simeq D$ is pro-$\pi$, every finite quotient of $L$ is $\pi$-separable so that, by the profinite version of \cite[Theorem 9.1.6]{Rob96}, $L$ has a Hall $\pi$-subgroup $G$. Then $N = G \cap H$ is a Hall $\pi$-subgroup of $H$ and $G/N \simeq D$. Since $\calC$ contains every finite soluble $\pi$-group and is closed under extensions, $G$ is pro-$\calC$.

Define $A = \prod_{i=1}^r P_i$, $B = D \times A$ and $\Delta_i = \{(p,p): p \in P_i\}$, identifying $P_i$ with its corresponding factor in $A$. The projection $B \to A$ induces a rigid epimorphism $\alpha\colon (B,Y) \to (A,X)$, where
$$X = \bigcup_{i=1}^r P_i \backslash A,\qquad Y = \bigcup_{i=1}^r \Delta_i \backslash B.$$
The canonical homomorphism $q\colon H \to A$, identifying each $P_{i,d}$ with $P_i$, is $D$-invariant and so extends to $L$ by killing $D$. Together with the vertex map $Dl \mapsto P_1q(l)$ and $P_{i,1}l \mapsto P_iq(l)$, it induces a morphism $\varphi\colon (G, V(S)) \to (A, X)$. Consider the rigid $\calC$-embedding problem
$$\begin{tikzpicture}[>=Stealth, every node/.style={inner sep=2pt}]
\node (GV) at (3.4,0)     {$(G,V(S))$};
\node (BY) at (0,-1.8)    {$(B,Y)$};
\node (AX) at (3.4,-1.8)  {$(A,X).$};

\draw[dashed,->] (GV) -- node[above left] {$\psi$} (BY);
\draw[->] (GV) -- node[right] {$\varphi$} (AX);
\draw[-{Stealth[sep=-1.5pt] Stealth}]
  (BY) -- node[below] {$\alpha$} (AX);
\end{tikzpicture}$$
Suppose that it admits a solution $\psi$. By Hall's theorem, for each $i$ there exists $h_i \in H$ such that $P_{i,1}^{h_i} \leq N$. Since $\psi$ is a morphism of group-piles, $\psi(P_{i,1}^{h_i})$ is contained in a conjugate
of $\Delta_i$, and equality holds since $\alpha\psi = q|_G$ is injective on $P_{i,1}^{h_i}$. Thus the projection of $\psi(N)$ to $D$ contains a Sylow subgroup of $D$ for each prime dividing $|D|$. It follows that $\psi(N)$ projects onto $D$, a contradiction.

To see where the argument in Proposition~\ref{prop:simply connected} fails, let $\Gamma$ be the graph with vertex set $Y$ constructed in its proof, identifying $D$ with $D \times \{1\} \leq B$. Put $e_1 = P_1$ and, for $i \neq 1$, let $e_i$ be the image of the edge $(\Delta_1,\Delta_i)$ in $\Gamma/D$. The vertex map of $\varphi$ extends to a qmorphism $\tau \colon S \to \Gamma/D$ by setting $\tau(i,l) = e_i q(l)$.

Suppose that $\tau$ admits a lift $u \colon S \to \Gamma$. Composing with the action of an element of $D$, we may assume that $u(D) = \Delta_1$. There is then a unique continuous map
$\lambda\colon H \to D$ such that
$$u(Dh) = \Delta_1(\lambda(h),q(h)).$$
By the construction of $\tau$ and the lifting property of $u$, we have
$$u(P_{i,1}dh) = \Delta_i(\lambda(h),q(h))$$
for every $d \in D$ and $h \in H$. Since $P_{i,1}dp_{i,d} = P_{i,1}d$, we obtain
$$\lambda(p_{i,d}h) = p\lambda(h).$$
Since $\lambda(1) = 1$ and the subgroups $P_{i,d}$ generate $H$, it follows by continuity that $\lambda$ is a homomorphism sending $p_{i,d}$ to $p$. Thus $\lambda(H) = D$, contradicting the prosolubility of $H$. Then $\tau$ admits no lift to $\Gamma$. In particular, $\id_S$ is not a universal Galois $\calC$-covering, so $S$ is not $\calC$-simply connected by \cite[Thm.~3.7.1(b)]{Rib17}.\exampleend
\end{ex}

\section{Prosoluble subgroups of free profinite products}\label{sec:theorem1.3}

As mentioned in the introduction, the natural epimorphism from a free profinite product of prosoluble groups to the corresponding free prosoluble product need not be injective on its prosoluble subgroups. This is the case even for free profinite products of finite cyclic groups.

\begin{ex}
Consider $P = C_2 \amalg C_3$ and the natural epimorphism $\pi \colon P \to C_2 \amS C_3$. Since the alternating group $A_5$ is generated by an element of order two and an element of order three, it is a quotient of $P$. Thus $P$ is not prosoluble and $\ker \pi \neq 1$. Taking $1 \neq x \in \ker \pi$, we have that $\pi$ kills the non-trivial procyclic subgroup $\cic{x}$ of $P$.\exampleend
\end{ex}

Theorem~\ref{thm:embedding} allow us to embed a prosoluble subgroup of $A \amalg B$ in a free prosoluble product of $A \amS B$ and a free prosoluble group. The following lemma allows us to replace the latter by a procyclic group, keeping the other factor fixed.

For a profinite space $X$, denote its weight by $w(X)$.

\begin{lem}\label{lem:weight}
Let $M$ be an infinite pro-$\calC$ group and $X$ a profinite space with $w(X) \leq w(M)$. Then $M \amC F(X)$ embeds in $M \amC F(\{t\})$ by a map fixing $M$.
\end{lem}

\begin{proof}
Define $K = M \amC F(\{t\})$. Choose a prime $p$ with $C_p \in \calC$ and let $\pi \colon K \to C_p$ be the epimorphism killing $M$ and sending $t$ to a generator of $C_p$. By the Kurosh subgroup theorem \cite[Thm.~7.3.1]{Rib17}, the kernel of $\pi$ contains the free pro-$\calC$ product
$$M \amC M' \amC T,$$
where $M' = M^t$ and $T = \cic{t^p}$ is free pro-$\calC$ on $t^p$.

Since $M'$ is homeomorphic to $\{0,1\}^{w(M)}$, we may see $X$ as a closed subspace of $M'$ (see \cite[Lem.~1(a),(b)]{Har25}). By \cite[Cor.~5.3.3 and Ex. 5.1.3(b)]{Rib17}, the normal closure $N$ of $T$ in $T \amC M'$ is free pro-$\calC$ on the profinite space $\{(t^p)^m : m \in M'\}$, naturally homeomorphic to $M'$. By \cite[Lem.~5.5.1(b) and Ex. 5.1.3(b)]{Rib17}, the map $x \mapsto (t^p)^x$ induces an embedding $\varphi\colon F(X) \to N$. Together with the identity on $M$, this induces an embedding
$$M \amC F(X) \to M \amC (T \amC M') \leq K$$
by \cite[Thm.~5.5.6]{Rib17}.
\end{proof}

\begin{proof}[Proof of Theorem~\ref{thm:soluble}]
Consider $P = A \amalg B$, $L = A \amS B$ and $\pi\colon P \to L$ the natural epimorphism. Let $H \leq P$ be prosoluble. If one of the factors is trivial or both have order $2$, then $P$ is prosoluble. Thus $\pi$ is an isomorphism and we take $\iota = \pi|_H$. Otherwise, by \cite[Lem.~3.8]{Zal24}, $L$ contains a free prosoluble product
$$A \amS B^b \amS \cic{f},$$
where $b \in L$ and $f$ is a free generator of the free prosoluble factor in the decomposition given there. Thus there is an embedding
$$j \colon L \amS \hZ \to L$$
which is the identity on $A$ and sends $h \in B$ to $h^b$.

Define $T = (A \backslash P) \cup (B \backslash P)$. By \cite[Lem.~4.8]{Zal24}, $(H, T)$ is projective and so $\calS$-projective by \cite[Rem. 4.6]{Zal24}. Its stabilizers are the subgroups $H \cap D^g$, where $D \in \{A, B\}$ and $g \in P$. Since $\pi$ is injective on $A$ and $B$, it is injective on their conjugates so that is injective on the stabilizers of $(H, T)$. Applying Theorem~\ref{thm:embedding} to $\pi|_H$, we obtain an embedding
$$\zeta \colon H \to L \amS F(T).$$

Note that $w(L)$ is infinite since $L$ contains $\cic{f}$. By \cite[Prop.~2.6.1(a)]{RZ10}, each of $A$ and $B$ has at most $w(L)$ clopen subsets. By the universal property of $P = A \amalg B$, there are at most $w(L)$ homomorphisms from $P$ to each finite group, hence at most $w(L)$ open normal subgroups of $P$. Their cosets form a base. Since the coset maps defining $T$ are open, we obtain
$$w(T) \leq w(P) \leq w(L).$$

By Lemma~\ref{lem:weight} there is an embedding $\theta\colon L \amS F(T) \to L \amS \hZ$ fixing $L$. The composition
$$H \xhookrightarrow{\zeta} L \amS F(T) \xhookrightarrow{\theta} L \amS \hZ \xhookrightarrow{j} L$$
is the required embedding $\iota$.
\end{proof}

The embedding constructed in the proof of Theorem~\ref{thm:soluble} also allow us to describe the images of the intersections of $H$ with the conjugates of the free factors.

\begin{rmk}\label{rmk:conjugators}
With the notation of the proof of Theorem~\ref{thm:soluble}, for each $D \in \{A, B\}$ there is a continuous map $\ell_D \colon P \to L$ such that
$$\iota(h) = (ghg^{-1})^{\ell_D(g)} \qquad (g \in P, h \in H \cap D^g),$$
where we identify $D$ with its copy in $L$. In the exceptional cases of the proof, $\iota = \pi|_H$ and we take $\ell_D = \pi$. Otherwise, put $b_A = 1$ and $b_B = b$. For $g \in P$ and $h \in H \cap D^g$, put $t = Dg$ and $d = ghg^{-1} \in D$. Since $h$ fixes $t$, by \eqref{eq:conjugators} we have
$$\zeta(h) = k_t \pi(h) k_t^{-1} = d^{\pi(g) k_t^{-1}}.$$
As $\theta$ fixes $L$ and $j(d) = d^{b_D}$, we obtain
$$\iota(h) = j\theta(\zeta(h)) = d^{b_D j(\pi(g) \theta(k_t)^{-1})}.$$
Then the required identity holds with
$$\ell_D(g) = b_D j\big(\pi(g) \theta(k_{Dg})^{-1}\big).$$
The continuity of $\ell_D$ follows from that of the maps $g \mapsto Dg$ and $t \mapsto k_t$.
\end{rmk}

\section{Absolute Galois groups}\label{sec:galois}

Now we prove our last main result which was inspired by \cite{Bar26}. The first step in the proof of Theorem~\ref{thm:galois} is to show that, if the stabilizers of a projective group-pile $(G,T)$ are pro-$p$, then the canonical epimorphism $G \to G(p)$ induces a rigid epimorphism onto a projective group-pile.

We prove the following more general result:

\begin{prop}\label{prop:maximal-p}
Let $p$ be a prime and $(G,T)$ a projective group-pile. Let $\pi\colon G \to Q = G(p)$ be the canonical epimorphism, $N = \ker\pi$ and $q_N\colon T \to T/N$ the quotient map. Then the following hold:
\begin{enumerate}
\item[(i)] For each $t \in T$, $\pi$ induces an isomorphism $G_t(p)\to Q_{q_N(t)}$. In particular, $(\pi,q_N)$ is a rigid epimorphism if, and only if, each $G_t$ is pro-$p$.
    
\item[(ii)] $(Q,T/N)$ is projective.
\end{enumerate}
\end{prop}

\begin{proof}
\begin{enumerate}
\item[(i)] Fix $t \in T$. Applying Theorem~\ref{thm:embedding} with $\rho = \id_G$ and conjugating the image of $G$, we may assume that $G \leq K = L\amalg F$ and $G_t = G \cap L$, where $L$ is a copy of $G$.

As $U$ ranges over the open subgroups of $K$ containing $G$,
the groups $U \cap L$ form an inverse system under inclusion,
with inverse limit $G_t$. Thus every homomorphism from $G_t$ to a finite group extends to some $U\cap L$ by \cite[Lem.~1.1.16(b)]{RZ10}. By the Kurosh subgroup theorem \cite[Thm.~7.3.1]{Rib17}, $U \cap L$ is a free factor of $U$, so the homomorphism extends to $U$ and hence to $G$.

It follows that every finite $p$-quotient of $G_t$ factors through $\pi|_{G_t}$. Thus $G_t(p) \simeq \pi(G_t) = Q_{q_N(t)}$. The assertion about rigidity follows from \cite[Rem.~4.2]{HZ23}.

\item[(ii)] Let $\classp$ be the class of finite $p$-groups. Every morphism from $(G,T)$ to a pro-$p$ group-pile factors through $(\pi, q_N)$, since its group component kills $N$ and its space component is constant on $N$-orbits. Thus the projectivity of $(G,T)$ implies the $\classp$-projectivity of $(Q,T/N)$.

The proof of Corollary~\ref{cor:simply connected} for $\classp$ gives an action of $Q$ on a pro-$p$ tree with trivial edge stabilizers (see \cite[Cor.~6.3.6]{Rib17}). The image of $T/N$ in the vertex set contains every vertex with non-trivial stabilizer. Thus $(Q,T/N)$ is projective by \cite[Thm.~1.4]{HZ23}.
\end{enumerate}
\end{proof}

If $G$ is finitely generated, each $G_t$ is a retract of $G$ (cf. \cite[Problem~1(b)]{Zal23}). In fact, for each open normal subgroup $V$ of $G_t$, the set of extensions of the quotient map $G_t\to G_t/V$ to $G$ is nonempty by the proof of (i) and finite since $G$ is finitely generated. These sets form an inverse system whose limit is nonempty by \cite[Prop.~1.1.4]{RZ10}. Any element of the limit gives a retraction $G \to G_t$. So we can state the following:

\begin{coro}\label{cor:retract}
Let $(G,T)$ be a projective group-pile with $G$ finitely
generated. Then each $G_t$ is a retract of $G$.
\end{coro}

We next give a relative form of Mel'nikov's criterion (see \cite[Prop.~2.4]{Mel99}) for projective group-piles (cf. \cite[Thm.~3]{Har25} and \cite[Thm.~2]{Bar26}). The problem of realizing a given epimorphism as a restriction map for strongly relatively projective groups with an \'etale compact family and a perfect base field was treated by F.~Pop (see \cite[Thm.~3.4]{Pop03}). D.~Haran, M.~Jarden and F.~Pop considered the same problem for proper projective group structures (see \cite[Main~Theorem~(b)]{HJP07}).

\begin{prop}\label{prop:galois-restriction}
Let $(G,T)$ be a projective group-pile, $k$ a field and $\rho\colon G \to G_k$ a homomorphism injective on each $G_t$. Then there exist a separably generated extension $E/k$ and an isomorphism $\theta\colon G \to G_E$ such that
$$\res_{E/k}\theta = \rho.$$
If $\rho$ is onto, then $E/k$ is regular.
\end{prop}

\begin{proof}
By Theorem~\ref{thm:embedding}, there is an embedding $\zeta\colon G \to G_k \amalg F$ with $r\zeta = \rho$, where $F$ is a free profinite group on a profinite space and $r$ is the canonical retraction onto $G_k$.

Since $F$ is projective, \cite[Cor.~23.1.2]{FrJ08} gives a field $k'$ containing an algebraic closure of $k$ with $G_{k'} \simeq F$. Following Haran's construction in the proof of \cite[Thm.~9]{Har25}, we apply \cite[Lem.~7]{Har25} to $k$ and $k'$ to obtain fields $K_1,K_2$ such that $\res_{K_1/k}$ is an isomorphism, $\res_{K_2/k}$ is trivial and $G_{K_2} \simeq F$. Applying \cite[Thm.~3.3]{HJK00} with $K = K_1 \cap K_2$, we obtain an extension $L/k$ with $G_L=G_{L_1}\amalg G_{L_2}$ and $\res_{L_i/K_i}$ an isomorphism for $i=1,2$. Thus there is an isomorphism
$$\beta\colon G_k \amalg F \to G_L,\qquad \res_{L/k}\beta = r.$$

Let $M$ be the fixed field of $\beta\zeta(G)$ in $L_s$. Then $\beta\zeta\colon G \to G_M$ is an isomorphism and $\res_{M/k}\beta\zeta = r\zeta = \rho$.

Choose a transcendence basis $Z$ of $M/k$ and let $E$ be the relative separable closure of $k(Z)$ in $M$. Then $E/k$ is separably generated and $M/E$ is purely inseparable. Thus $\res_{M/E}\colon G_M \to G_E$ is an isomorphism and we may take $\theta = \res_{M/E}\beta\zeta$. If $\rho$ is onto, then $E \cap k_s=k$, so $E/k$ is regular.
\end{proof}

\begin{proof}[Proof of Theorem~\ref{thm:galois}]
Set $N = \ker\pi$. By Proposition~\ref{prop:maximal-p}, $(\pi,q_N)\colon (G,T) \to (G(p),T/N)$ is a rigid epimorphism onto a projective group-pile. It therefore admits a section by \cite[Prop.~5.4]{HZ23}. In particular, $\pi$ splits. If $G \simeq G_K$, the image of a section corresponds to a separable algebraic extension of $K$ with absolute Galois group isomorphic to $G(p)$.

Conversely, let $\lambda\colon G(p) \to G_k$ be an isomorphism. By Proposition~\ref{prop:maximal-p}(i), $\lambda\pi$ is injective on each $G_t$. Since it is onto, Proposition~\ref{prop:galois-restriction} gives a regular extension $E/k$ and an isomorphism $\theta\colon G \to G_E$ such that $\res_{E/k}\theta = \lambda\pi$. Finally,
$$\Gal(E_s/Ek_s) = \ker\res_{E/k} = \theta(N) = \ker(G_E \to G_E(p)),$$
so $Ek_s$ is the maximal pro-$p$ extension of $E$.
\end{proof}

In the equivalence of Theorem~\ref{thm:galois}, one may replace $G(p)$ by any subgroup $U$ of $G$ containing a Sylow $p$-subgroup, just note that $U$ contains a conjugate of the image of a section of $\pi$, so the assertion follows by the Galois correspondence.

Let $H$ be the free profinite product of a sheaf of pro-$p$ groups. By \cite[Lem.~5.12]{HZ23} (see also \cite[Lem.~4.8 and the paragraph preceding Prop.~4.10]{Zal24}), every closed subgroup $G$ of $H$ admits a projective group-pile with pro-$p$ stabilizers. Theorem~\ref{thm:galois} therefore applies to $G$ and $G(p)$. Taking $G = H$ recovers \cite[Prop.~6 and Thm.~7]{Bar26}.

The class of groups in Theorem~\ref{thm:galois} is strictly larger than the class of free profinite products of sheaves of pro-$p$ groups. In fact, let $q \neq p$ be a prime and put $G = C_p \amalg \Z_q$. Since $\Z_q$ is a retract of $\hZ$, it is projective, then $(G, C_p \backslash G)$ is projective by \cite[Lem.~4.8]{Zal24} and its stabilizers are conjugate to $C_p$. On the other hand, $G$ has quotient of order $q$, whereas every homomorphism from a free profinite product of a sheaf of pro-$p$ groups to $C_q$ is trivial on each fiber and so trivial.

\begingroup
\small
\raggedright

\endgroup

\end{document}